\documentclass[10pt,reqno,a4paper]{amsart}

\usepackage{mathrsfs}
\usepackage{dsfont} % used in \I
\usepackage{upgreek}
\usepackage{amssymb}
\usepackage{amsmath}
\usepackage{tikz} % needed for \woroperp
\usepackage{graphicx} % required for \scalebox
\usepackage[hidelinks]{hyperref}

\usepackage{geometry}
\newtheorem{proposition}{Proposition}[section]
\newtheorem{theorem}[proposition]{Theorem}
\newtheorem{corollary}[proposition]{Corollary}
\theoremstyle{definition}
\newtheorem{definition}[proposition]{Definition}
\newtheorem{remark}[proposition]{Remark}

\newcommand{\comp}{\circ}
\newcommand{\cst}{\ensuremath{\mathrm{C}^*}}
\newcommand{\ee}{\mathrm{e}}
\newcommand{\hh}[1]{\widehat{#1}}
\newcommand{\I}{\mathds{1}}
\newcommand{\id}{\mathrm{id}}
\newcommand{\ii}{\mathrm{i}}
\newcommand{\is}[2]{{\left\langle{#1}\:\vline\:#2\right\rangle}}
\newcommand{\ket}[1]{{\left|#1\right\rangle}}
\newcommand{\bra}[1]{{\left\langle#1\right|}}
\newcommand{\iTs}[3]{\left\langle#1\:\vline\:#2\:\vline\:#3\right\rangle}
\newcommand{\ph}{\varphi}
\newcommand{\tens}{\otimes}
\newcommand{\atens}{\otimes_{\text{\tiny{alg}}}}

\newcommand{\woroperp}{\mathbin{\tikz[baseline=-0.35ex]{
    \draw[line width=0.075em] (0,0) circle (0.42em);
    \draw[line width=0.065em] (-0.38em,-0.15em) -- (0.38em,-0.15em);
    \draw[line width=0.065em] (0,-0.15em) -- (0,0.42em);
}}}
\newcommand{\smallworoperp}{\raisebox{0.5ex}{\scalebox{0.78}{$\woroperp$}}}

\newcommand{\CC}{\mathbb{C}}
\newcommand{\GG}{\mathbb{G}}
\newcommand{\HH}{\mathbb{H}}

\newcommand{\RR}{\mathbb{R}}

\newcommand{\TT}{\mathbb{T}}
\newcommand{\XX}{\mathbb{X}}
\newcommand{\ZZ}{\mathbb{Z}}

\newcommand{\cH}{\mathscr{H}}
\newcommand{\cK}{\mathscr{K}}
\newcommand{\cL}{\mathscr{L}}

\newcommand{\bA}{\boldsymbol{\mathnormal A}}
\newcommand{\ba}{\boldsymbol{a}}
\newcommand{\bB}{\boldsymbol{\mathnormal B}}
\newcommand{\bb}{\boldsymbol{b}}
\newcommand{\bc}{\boldsymbol{c}}
\newcommand{\bd}{\boldsymbol{d}}
\newcommand{\bh}{\boldsymbol{h}}
\newcommand{\bm}{\boldsymbol{m}}
\newcommand{\bn}{\boldsymbol{n}}
\newcommand{\bs}{\boldsymbol{s}}
\newcommand{\bv}{\boldsymbol{v}}
\newcommand{\bz}{\boldsymbol{z}}

\newcommand{\gM}{\mathfrak{M}}
\newcommand{\gN}{\mathfrak{N}}

\DeclareMathOperator{\B}{B}
\DeclareMathOperator{\C}{C}
\DeclareMathOperator{\E}{E}

\DeclareMathOperator{\K}{\mathbb{K}}
\DeclareMathOperator{\LL}{\mathbb{L}}
\DeclareMathOperator{\M}{\mathbb{M}}
\DeclareMathOperator{\Mor}{Mor}

\title{On coherent states on quantum groups}

\author{Piotr M.~So{\l}tan}
\address{University of Warsaw,
Faculty of Physics,
Department of Mathematical Methods in Physics}
\email{piotr.soltan@fuw.edu.pl}

\keywords{compact quantum group, non-compact quantum group, coherent states}

\makeatletter
\@namedef{subjclassname@2020}{\textup{2020} Mathematics Subject Classification}
\makeatother

\subjclass[2020]{81R30, 46L67, 20G42, 81R50}
\begin{document}

\begin{abstract}
We present a self-contained and thoroughly streamlined account of the theory of coherent states on compact quantum groups on $\mathrm{C}^*$-algebra level specifically addressing issues such as the stabilizer (quantum) subgroup of a state and the corresponding quantum homogeneous space, the resolution of identity and the reproducing kernel associated with a family of coherent states.

Next, motivated by this theory we construct an example of a family of coherent states on the non-compact locally compact quantum group $\mathrm{E}_q(2)$. There coherent states arise from a vector in an infinite-dimensional irreducible representation of $\mathrm{E}_q(2)$. We study the stabilizer subgroup prove the resolution of identity formula and discuss the behavior of the associated reproducing kernel paying close attention to various technical issues arising in the operator algebraic framework.
\end{abstract}

\maketitle

\section{Introduction}

The theory of coherent states is one of the cornerstones of modern quantum physics (\cite{Robert-Combescure-2021,Derezinski-Gerard-2013}). In the seminal article \cite{Perelomov-1972} A.~Perelomov introduced the natural generalization of these objects to arbitrary Lie groups thereby inviting their further investigation by mathematicians and physicists. Consequently, after the introduction of the theory of quantum groups, a number of authors produced examples (\cite{Aizawa-Chakrabarti-2009,Aizawa-Chakrabarti-2010}) and some general theory (\cite{Jurco-1991,Jurco-Stoicek-1996}) of a generalization of the notion of coherent states to the case when the underlying group is replaced by (typically compact) quantum group. These papers were
very algebraic in nature and for the most part very example-specific. The general theory -- especially as developed in \cite{Jurco-Stoicek-1996} -- uses a lot of structure which in the modern language of \cst-algebraic quantum groups is not necessary. As a result some of the authors develop the theory of coherent sates on objects such as the quantum $\operatorname{SU}(1,1)$ group which is known not to exists on the analytic level (\cite[Section 4]{Woronowicz-1991-2}). There are no worked-out examples of coherent states on genuine non-compact locally compact quantum groups and the representations involved in the known examples are always finite-dimensional.

In this paper we propose a concise yet self-contained account of the theory of coherent states on compact quantum groups which is in effect a rather simple matter, followed by one completely worked-out example of a family of coherent states on a non-compact locally compact quantum group defined by a vector from an infinite-dimensional irreducible representation of that quantum group. We give a precise meaning and prove formulas invoked by Perelomov such as the resolution of identity and the behavior of the reproducing kernel defined by a family of coherent states in the analytic framework of \cst-algebraic quantum groups. In the non-compact example this involves a number of technical complications which we try to resolve in as straightforward way as possible.

The paper is divided into three sections. The introduction which includes an account the most important elements of the theory of compact quantum groups, their representations, subgroups and quotient homogeneous spaces. The next section provides a complete exposition of the general theory of coherent states on compact quantum groups with the discussion of the stabilizer (quantum) subgroup, the resolution of identity and the reproducing kernel. Finally Section \ref{sect:non-compact} is devoted to the study of one example of a family of coherent states on the non-compact quantum group $\E_q(2)$. The relevant background information on $\E_q(2)$ and its representations is provided and the topics covered earlier for compact quantum groups are discussed again for the one specific example of coherent states. The author hopes that the brief treatment of the theory for general compact quantum groups may serve as motivation and source of intuition for the discussion presented in the third section. At the end of the paper we include a short appendix in which we take the opportunity to correct an erroneous statement from our paper \cite{Soltan-2010} dealing with the algebra $\C_0(\E_q(2)/\TT)$ which turns out to be relevant for the family of coherent states discussed in Section \ref{sect:non-compact}.

Before proceeding with our task let us introduce a piece of notation which will be used throughout the paper: if $\cH$ is a Hilbert space and $\xi,\eta \in \cH$ then $\omega_{\xi,\eta}$ will denote the linear functional on $\B(\cH)$ defined by $\omega_{\xi,\eta} = \is{\xi}{T\eta}$ written also as $\iTs{\xi}{T}{\eta}$. This will sometimes be applied to elements of tensor products of the form $\B(\cH) \tens A$ (with $A$ some \cst-algebra) and instead of the standard notation for the slice map $\omega_{\xi,\eta} \tens \id$ from this tensor product to $A$ we will sometimes (following e.g.~\cite[Section 7]{Woronowicz-1998}) keep using the notation $\iTs{\xi}{X}{\eta}$ also for $X \in \B(\cH) \tens A$.

\subsection{Compact quantum groups}\label{sect:intro-cqg}\hspace*{\fill}

The theory of compact quantum groups has undergone tremendous development since its beginnings in the 1980s. The fundamental papers presenting the main aspects of the theory are \cite{Woronowicz-1987-1,Woronowicz-1987-2,Woronowicz-1998} while the first chapter of the monograph \cite{Neshveyev-Tuset-2008} provides a very thorough modern account all the most important developments. For the convenience of the reader (and in order to introduce the notation) we will recall below the basic definitions of the theory of compact quantum groups.

\begin{definition}\label{def:cqg}
A \emph{compact quantum group} $\GG$ is described by a pair $(\C(\GG),\Delta)$ consisting of a \cst-algebra $\C(\GG)$ and a unital $*$-homomorphism $\Delta\colon \C(\GG) \to \C(\GG) \tens \C(\GG)$ which is \emph{coassociative}, i.e.~satisfies $(\Delta \tens \id) \comp \Delta = (\Delta \tens \id) \comp \Delta$ and such that the \emph{cancellation laws} hold, i.e.~the sets
\[
\begin{aligned}
\bigl\{\Delta(a)(\I \tens b) \:\vline\: a,b \in \C(\GG)\bigr\}
&&\text{and}&&
\bigl\{(a \tens \I)\Delta(b) \:\vline\: a,b \in \C(\GG)\bigr\}
\end{aligned}
\]
are linearly dense in $\C(\GG) \tens \C(\GG)$.
\end{definition}

Despite the suggestive notation, in Definition \ref{def:cqg} the \cst-algebra $\C(\GG)$ is not assumed to be commutative. Furthermore the tensor product used in the definition is the minimal tensor product of \cst-algebras.

Any compact group $G$ can be viewed as a compact quantum group by taking the \cst-algebra $\C(G)$ of continuous functions on $G$ and introducing on it the comultiplication defined by $\Delta(f)(g_1,g_2)=f(g_1g_2)$ which has values in $\C(G \times G) \cong \C(G) \tens \C(G)$. In fact these are all the examples of compact quantum groups $\GG$ with $\C(\GG)$ commutative. We call such compact quantum groups \emph{classical}.

In analogy to the commutative situation, the \emph{Haar measure} on a compact quantum group $\GG$ is a state (positive normalized functional) $\bh$ on $\C(\GG)$ such that
\[
(\bh \tens \id)\Delta(a) = \bh(a)\I = (\id \tens \bh)\Delta(a)
\]
for all $a \in \C(\GG)$. In the classical case $\bh$ is exactly the integration with respect to the normalized Haar measure on the group. The central pillar of the theory is the following theorem:

\begin{theorem}[S.L.~Woronowicz]
Let $\GG$ be a compact quantum group. Then there exists a Haar measure on $\GG$ and it is unique.
\end{theorem}

Next we introduce the notion of a finite-dimensional unitary representation of a compact quantum group.

\begin{definition}\label{def:repG}
Let $\GG$ be a compact quantum group and $\cH$ a finite-dimensional Hilbert space. A \emph{unitary representation} of $\GG$ on $\cH$ is a unitary element $U$ of the \cst-algebra $\B(\cH) \tens \C(\GG)$ such that
\begin{equation}\label{eq:DeltaU}
(\id \tens \Delta)U = U_{12}U_{13},
\end{equation}
where $U_{12}$ and $U_{13}$ are the images of $U$ under the $*$-homomorphisms $\B(\cH) \tens \C(\GG) \to \B(\cH) \tens \C(\GG) \tens \C(\GG)$ determined by $A \tens b \mapsto A \tens b \tens \I$ and $A \tens b \mapsto A \tens \I \tens b$ respectively.\footnote{This \emph{leg numbering notation} (see e.g.~\cite[Section 1.3]{Neshveyev-Tuset-2008}) will be used throughout the paper.} The \emph{dimension} of $U$ is by definition equal to $\dim{\cH}$.
\end{definition}

Let $\cH$ be a finite-dimensional Hilbert space and let $\{\xi_0,\xi_1,\dotsc,\xi_n\}$ be an orthonormal basis of $\cH$. Furthermore let $A$ be a \cst-algebra and take $X \in \B(\cH) \tens A$. Then we can write
\[
X = \sum_{i,j} \ket{\xi_i}\bra{\xi_j} \tens x_{i,j},
\]
where the elements $x_{i,j} \in A$ are defined using the functionals $\omega_{\xi_i,\xi_j}$ described earlier: $x_{i,j} = (\omega_{\xi_i,\xi_j} \tens \id)X$. As also mentioned earlier, this last element is also sometimes written as $\iTs{\xi_i}{X}{\xi_j}$. Now if $\GG$ is a compact quantum group and $U \in \B(\cH) \tens \C(\GG)$ is a unitary representation of $\GG$ on $\cH$ then the elements $u_{i,j} = \iTs{\xi_i}{U}{\xi_j} \in \C(\GG)$ are called the \emph{matrix elements} of $U$ with respect to the chosen basis. Clearly the span of $\{u_{i,j}\}$ as well as the algebra generated by them are independent of the choice of the basis. Since $U$ is a unitary representation, the matrix
\[
\begin{bmatrix}
u_{1,1} & \dotsm & u_{1,n}\\
\vdots  & \ddots & \vdots \\
u_{n,1} & \dotsm & u_{n,n}
\end{bmatrix}
\]
is unitary, and \eqref{eq:DeltaU} is equivalent to
\[
\Delta(u_{i,j})=\sum_k u_{i,k} \tens u_{k,j},
\qquad i,j=1,\dotsc,n
\]
This makes it easy to see that in case $\GG$ is a classical compact group $G$, under the identification $\B(\cH) \tens \C(G) \cong \C(G,\B(\cH))$ a representation as defined in Definition \ref{def:repG} is exactly a continuous multiplicative function whose values are unitary operators on $\cH$.

A representation $U \in \B(\cH) \tens \C(\GG)$ is \emph{irreducible} if the only projections $P \in \B(\cH)$ such that $(P \tens \I) U = U (P \tens \I)$ are $0$ and $\I$. It was established already in \cite{Woronowicz-1987-2} that any finite-dimensional representation is in an appropriate sense equivalent to a direct sum of irreducible representations. Throughout this and the next section we will omit ``finite-dimensional'' when dealing with irreducible representations (cf.~\cite[Theorem 4.4]{Woronowicz-1998}, \cite[Section 1.5]{Neshveyev-Tuset-2008}).

The modular theory of the Haar measure (see \cite[Section 1.7]{Neshveyev-Tuset-2008}) provides for every finite-dimensional unitary representation $U \in \B(\cH) \tens \C(\GG)$ a certain strictly positive operator $\uprho_U \in \B(\cH)$ determined uniquely by conditions whose precise explanation would take us far off topic. This operator will make its appearance in Section \ref{sect:resolution} and for all relevant details we refer the reader to \cite[Chapter 1]{Neshveyev-Tuset-2008} or \cite[Section 7]{Woronowicz-1998}.

Similarly to how a compact quantum group $\GG$ is described by a \cst-algebra $\C(\GG)$ (without any assumption of commutativity on $\C(\GG)$) we say that a \emph{compact  quantum space} $\XX$ is described by a unital \cst-algebra $\C(\XX)$ without assuming anything about the latter. Then we say that $\GG$ \emph{acts from the left} on $\XX$ if there exists a unital $*$-homomorphism $\alpha \colon \C(\XX) \to \C(\GG) \tens \C(\XX)$ such that
\[
(\id \tens \alpha) \comp \alpha = (\Delta \tens \id) \comp \alpha
\]
and $\{(a \tens \I)\alpha(b) \:\vline\: a \in \C(\GG),\: b \in \C(\XX)\}$ is linearly dense in $\C(\GG) \tens \C(\XX)$. The reader is invited to consult e.g~\cite{Podles-1995} (where  however the emphasis is on \emph{right} actions) or \cite{Soltan-2010}. We say that the action described by $\alpha$ is \emph{ergodic} if $\{a \in \C(\XX) \:\vline\: \alpha(a) = \I \tens a\} = \CC\I$. It is known that in this case there exists a unique state $\ph$ on $\C(\XX)$ which is \emph{invariant} for the action $\alpha$, i.e.~it satisfies
\[
(\id \tens \ph)\alpha(a) = \ph(a)\I, \qquad a \in \C(\XX)
\]
(see e.g.~\cite{Boca-1995}).

A typical example of an ergodic action comes from the quotient construction. Let $\GG$ and $\HH$ be compact quantum groups. For clarity we will denote the comultiplications on $\C(\GG)$ and $\C(\HH)$ respectively by $\Delta_\GG$ and $\Delta_\HH$. We say that $\HH$ is a \emph{quantum subgroup} of $\GG$ if there is a surjective unital $*$-homomorphism $\rho \colon \C(\GG) \to \C(\HH)$ such that $(\rho \tens \rho) \comp \Delta_\GG = \Delta_\HH \comp \rho$. Then the quotient space $\GG/\HH$ is the quantum space described by the \cst-algebra
\[
\C(\GG/\HH) = \bigl\{ a \in \C(\GG) \:\vline\: (\id \tens \rho)\Delta_\GG(a) = a \tens \I \bigr\}.
\]
It is known that the quantum space $\GG/\HH$ carries a left action of $\GG$ defined by $\alpha = \bigl.\Delta_{\GG}\bigr|_{\C(\GG/\HH)}$ (see \cite{Podles-1995}) and this action is ergodic.

Since $\C(\GG/\HH)$ is a subalgebra of $\C(\GG)$ (in face a so called \emph{left coideal}) it is easy to identify the unique invariant functional. Clearly $\ph = \bigl.\bh\bigr|_{\C(\GG/\HH)}$ is the unique invariant state.

There is a conditional expectation $E \colon \C(\GG) \to \C(\GG/\HH)$ given by
\[
E(a) = (\id \tens \bh_\HH)\Delta(a)
\]
(where $\bh_\HH$ is the Haar measure on the compact quantum group $\HH$, see \cite{Soltan-2010}) and we have a version of a ``disintegration formula'' for the Haar measure $\bh_\GG$ on $\GG$:
\begin{equation}\label{eq:disintegration}
\bh_\GG(a) = \ph\bigl(E(a)\bigr), \qquad a \in \C(\GG).
\end{equation}
Indeed
\[
\begin{aligned}
\ph\bigl(E(a)\bigr) = (\bh_\HH \tens \ph) (\rho \tens \id) \Delta(a)
&= (\bh_\HH \comp \rho) \bigl((\id \tens \bh_\GG)\Delta(a)\bigr)\\
&= \bh_\HH\bigl(\rho\bigl(\bh_\GG(a)\I\bigr)\bigr) = \bh_\GG(a) \bh_\HH(\I) = \bh_\GG(a).
\end{aligned}
\]

\section{Coherent states on compact quantum groups}\label{sect:CSonCQGs}

Let $\GG$ be a compact quantum group and $U \in \B(\cH) \tens \C(\GG)$ a unitary representation of $\GG$ on a finite-dimensional Hilbert space $\cH$. For any $\psi \in \cH$ the expression $U(\psi \tens \I)$ makes prefect sense as an element of the vector space $\cH \tens \C(\GG)$. With view to the discussion of an analogous object in Section \ref{sect:non-compact} we want to adopt an alternative view of this object.

The vector $\psi$ defines a linear map $\ket{\psi} \colon \CC \to \cH$ mapping $1$ to $\psi$. Thus $\ket{\psi} \tens \I$ is a mapping $\C(\GG) = \CC \tens \C(\GG) \to \cH \tens \C(\GG)$ acting as follows:
\[
\C(\GG) \ni a \longmapsto \psi \tens a \in \cH \tens \C(\GG).
\]
This map is an adjointable map of Hilbert \cst-modules over $\C(\GG)$ (\cite{Lance-1995}). Furthermore $U \in \B(\cH) \tens \C(\GG)$ is in a similar way a linear map $\cH \tens \C(\GG) \to \cH \tens \C(\GG)$ and hence the composition $U(\ket{\psi} \tens \I)$ is in effect a map $\C(\GG) \to \cH \tens \C(\GG)$ which, moreover, is adjointable as a map of Hilbert \cst-modules over $\C(\GG)$. We will denote this map by $\ket{\Psi}$:
\[
\ket{\Psi} = U\bigl(\ket{\psi} \tens \I\bigr) \colon \C(\GG) \longrightarrow \cH \tens \C(\GG).
\]
We will refer to $\ket{\Psi}$ as the \emph{family of coherent states} on $\GG$ determined by the vector $\psi$. In case $\GG$ is a classical compact group $G$, under the natural identification $\B(\cH) \tens \C(\GG) \cong \C(\GG,\B(\cH))$ this element is precisely the function $G \ni g \mapsto U(g)\psi \in \cH$.

The adjoint $\bra{\Psi}$ of $\ket{\Psi}$ is an map $\cH \tens \C(\GG) \to \C(\GG)$ and hence the composition $\ket{\Psi}\bra{\Psi}$ is an adjointable map $\cH \tens \C(\GG) \to \cH \tens \C(\GG)$ an, as such, an element of $\B(\cH) \tens \C(\GG)$. Note that we can express $\bra{\Psi}$ as
\[
\bra{\Psi} = \bigl(\bra{\psi} \tens \I\bigr)U^*
\]
where $\bra{\psi}$ is the hermitian adjoint of $\ket{\psi}$, i.e.~the map $\cH \ni \xi \mapsto \is{\psi}{\xi} \in \CC$. With this notation we can write
\[
\ket{\Psi} \bra{\Psi} = U\bigl(\ket{\psi}\bra{\psi} \tens \I \bigr)U^*.
\]
This last element is obviously the analog of the mapping $G \ni g \mapsto \ket{U(g)\psi}\bra{U(g)\psi} \in \B(\cH)$ for a representation $U$ of a classical compact group $G$. This family is -- perhaps more appropriately -- also referred to as the family of coherent states, and so we will also call the element $\ket{\Psi}\bra{\Psi}$ the family  of coherent states on $\GG$ determined by $\psi$.

\subsection{The stabilizer subgroup of a state}\hspace*{\fill}

In this section we will construct the quantum subgroup which is an analogue of the classical stabilizer subgroup of the state defined by the vector $\psi$ (i.e.~the class of $\psi$ with respect to the relation of being proportional). Note that the class of a norm one vector $\psi$ is preserved by operators $U(g)$ ($g \in G$) if and only if the Schwarz inequality $|\is{\psi}{U(g)\psi}|\leq\|\psi\|\|U(g)\psi\| = \|\psi\|^2 = 1$ is an equality. In other words this happens if and only if coefficient function $g \mapsto \is{\psi}{U(g)\psi}$ is a unitary element of $\C(G)$.

\begin{theorem}\label{thm:DeltaBar}
Let $\GG$ be a compact quantum group, $U \in \B(\cH) \tens \C(\GG)$ a finite-dimensional unitary representation of $\GG$ and fix a vector $\psi \in \cH$ of norm $1$. Define $u_\psi = \iTs{\psi}{U}{\psi} \in \C(\GG)$ and let $J$ be the closed two-sided ideal in $\C(\GG)$ generated by $u_\psi^* u_\psi - \I$ and $u_\psi u_\psi^* - \I$. Finally let $\C(\HH_\psi)$ denote the \cst-algebra $\C(\GG)/J$ and let $\rho$ be the quotient homomorphism $\C(\GG) \to \C(\HH_\psi)$. Then
\begin{enumerate}
\item\label{item:DeltaOnB} there is a unique unital $*$-homomorphism $\bar{\Delta} \colon \C(\HH_\psi) \to \C(\HH_\psi) \tens \C(\HH_\psi)$ such that $\bar{\Delta} \comp \rho = (\rho \tens \rho) \comp \Delta$,
\item\label{item:cgqStructure} the homomorphism $\bar{\Delta}$ is coassociative and makes $\HH_\psi$ into a compact quantum group which is a quantum subgroup of $\GG$ via the homomorphism $\rho$.
\end{enumerate}
\end{theorem}

\begin{proof}
Ad \eqref{item:DeltaOnB}. Let $\{\xi_0,\xi_1\dotsc,\xi_n\}$ be an orthonormal basis of $\cH$ such that $\xi_0 = \psi$ and let $\{u_{i,j}\}$ be the matrix elements of $U$ in this basis. Since $U$ is unitary we have
\[
\sum_{i=0}^n u_{i,0}^* u_{i,0} = \I = \sum_{j=0}^n u_{0,j} u_{0,j}^*
\]
for all $i,j \in \{0,\dotsc,n\}$ or, in other words
\[
(u_\psi^* u_\psi - \I) + \sum_{i=1}^n u_{i,0}^* u_{i,0} = 0
= (u_\psi u_\psi^* - \I) + \sum_{j=1}^n u_{0,j} u_{0,j}^*
\]
for all $i,j \in \{0,\dotsc,n\}$. Applying $\rho$ to both sides of all of these equations yields
\[
\sum_{i=1}^n \rho(u_{i,0})^* \rho(u_{i,0}) = 0 = \sum_{j=1}^n \rho(u_{0,j}) \rho(u_{0,j})^*.
\]
Such sums of positive elements are zero if and only if each term is zero, so
\begin{equation}\label{eq:piui0}
\rho(u_{i,0}) = 0 = \rho(u_{0,j}), \qquad i,j = 1,\dotsc,n.
\end{equation}

Next we note that
\[
\begin{aligned}
(\rho \tens \rho)\Delta(u_\psi) = (\rho \tens \rho)\Delta(u_{0,0})
&= (\rho \tens \rho)\sum_{k=0}^n u_{0,k} \tens u_{k,0}\\
&= \sum_{k=0}^n \rho(u_{0,k}) \tens \rho(u_{k,0}) = \rho(u_{0,0}) \tens \rho(u_{0,0})
= \rho(u_\psi) \tens \rho(u_\psi) = \I \tens \I.
\end{aligned}
\]
Consequently
\[
(\rho \tens \rho)\Delta(u_\psi^* u_\psi - I)
= \bigl((\rho \tens \rho)\Delta(u_\psi)\bigr)^* \bigl((\rho \tens \rho)\Delta(u_\psi)\bigr) - \I \tens \I = 0
\]
which proves that $\Delta(J) \subset \ker(\rho \tens \rho)$. It follows that with the notation $\C(\HH_\psi) = \C(\GG)/J$ we have a unique unital $*$-homomorphism $\bar{\Delta} \colon \C(\HH_\psi) \to \C(\HH_\psi) \tens \C(\HH_\psi)$ such that $\bar{\Delta} \comp \rho = (\rho \tens \rho) \comp \Delta$.

Ad \eqref{item:cgqStructure}. Clearly for any $a \in \C(\GG)$
\[
\begin{aligned}
(\bar{\Delta} \tens \id) \bar{\Delta}\bigl(\rho(a)\bigr)
= (\bar{\Delta} \tens \id) (\rho \tens \rho) \Delta(a)
&= (\rho \tens \rho \tens \rho) (\Delta \tens \id)\Delta(a)\\
&= (\rho \tens \rho \tens \rho) (\id \tens \Delta)\Delta(a)
= (\id \tens \bar{\Delta}) \bar{\Delta}\bigl(\rho(a)\bigr)
\end{aligned}
\]
i.e.~$\bar{\Delta}$ is coassociative. The density of $\bar{\Delta}(\C(\HH_\psi))(\I \tens \C(\HH_\psi))$ and $(\C(\HH_\psi) \tens \I)\bar{\Delta}(\C(\HH_\psi))$ in $\C(\HH_\psi) \tens \C(\HH_\psi)$ follows immediately from the fact that $\rho$ is surjective and intertwines the comultiplications and that the density conditions hold for $\GG$.
\end{proof}

\begin{definition}
The quantum subgroup $\HH_\psi$ of $\GG$ is the \emph{stabilizer subgroup} of the state defined by $\psi$.
\end{definition}

In the classical case (i.e.~with $\GG = G$ a compact group) the subgroup defined above is precisely the subgroup of those $g \in G$ for which $U(g) \psi$ is proportional to $\psi$.

\begin{proposition}\label{prop:inHpsi}
With the assumptions of Theorem \ref{thm:DeltaBar} we let $\ket{\Psi} = U(\ket{\psi} \tens \I)$. Then the element $\ket{\Psi}\bra{\Psi}$ of $\B(\cH) \tens \C(\GG)$ belongs to $\B(\cH) \tens \C(\GG/\HH_\psi)$.
\end{proposition}

\begin{proof}
As in the proof of Theorem \ref{thm:DeltaBar} we choose an orthonormal basis $\{\xi_0,\xi_1,\dotsc,\xi_n\}$ of $\cH$ such that $\xi_0 = \psi$ and let $\{u_{i,j}\}$ be matrix elements of $U$ with respect to this basis. Then
\[
\begin{aligned}
\ket{\Psi} &=
\begin{bmatrix}
u_{0,0}\\
\vdots\\
u_{n,0}
\end{bmatrix}
&\text{and}&&
\bra{\Psi} &=
\begin{bmatrix}
u_{0,0}^*&
\dotsm &
u_{n,0}^*
\end{bmatrix},
\end{aligned}
\]
so that
\begin{equation}\label{eq:Psiasmatrix}
\ket{\Psi}\bra{\Psi} =
\begin{bmatrix}
u_{0,0}u_{0,0}^* & u_{0,0}u_{1,0}^* & \dotsm & u_{0,0}u_{n,0}^* \\
u_{1,0}u_{0,0}^* & u_{1,0}u_{1,0}^* & \dotsm & u_{1,0}u_{n,0}^* \\
\vdots           & \vdots           & \ddots           & \vdots \\
u_{n,0}u_{0,0}^* & u_{n,0}u_{1,0}^* & \dotsm & u_{n,0}u_{n,0}^*
\end{bmatrix} \in \B(\cH) \tens \C(\GG).
\end{equation}
Furthermore applying $\Delta$ to matrix elements of $\ket{\Psi}\bra{\Psi}$ we obtain
\[
\Delta(u_{i,0}u_{j,0}^*) = \biggl(\sum_k u_{i,k} \tens u_{k,0}\biggr)
\biggl(\sum_l u_{j,l} \tens u_{l,0}\biggr)^*
= \sum_{k,l} u_{i,k}u_{j,l} \tens u_{k,0}u_{l,0}^*
\]
and hence
\[
(\id \tens \rho)\Delta(u_{i,0}u_{j,0}^*) = u_{i,0}u_{j,0}^* \tens \rho(u_\psi)
= u_{i,0}u_{j,0}^* \tens \I
\]
by \eqref{eq:piui0}.
\end{proof}

Proposition \ref{prop:inHpsi} is the analog of the fact that, as described in \cite{Perelomov-1972}, in the classical situation the family of coherent states is parameterized by the quotient of the whole group by the stabilizer subgroup.

To finish this section let us state an alternative description of the subgroup $\HH_\psi$ which is a special case of the construction presented in \cite[Section 1.3]{Bochniak-Chelstowski-Kasprzak-Soltan-2025}.

\begin{proposition}\label{prop:Hpsi2}
Let $P = \ket{\psi}\bra{\psi}$. Then the ideal $J$ from Theorem \ref{thm:DeltaBar} is generated by the matrix elements of $U(P \tens \I)U^* - P \tens \I$.
\end{proposition}

\begin{proof}
Let us fix  an orthonormal basis $\{\xi_0,\xi_1,\dotsc,\xi_n\}$ of $\cH$ as in the proof of Theorem \ref{thm:DeltaBar}, so that $\xi_0 = \psi$. In this basis the element $U(P \tens \I)U^* - P \tens \I$ of $\B(\cH) \tens \C(\GG)$ is
\[
\begin{bmatrix}
u_{0,0}u_{0,0}^* - \I & u_{0,0}u_{1,0}^* & \dotsm & u_{0,0}u_{n,0}^* \\
u_{1,0}u_{0,0}^* & u_{1,0}u_{1,0}^* & \dotsm & u_{1,0}u_{n,0}^* \\
\vdots           & \vdots           & \ddots & \vdots           \\
u_{n,0}u_{0,0}^* & u_{n,0}u_{1,0}^* & \dotsm & u_{n,0}u_{n,0}^*
\end{bmatrix},
\]
so in view of \eqref{eq:piui0} all matrix elements of $U(P \tens \I)U^* - P \tens \I$ belong to $J$.

Conversely if $J'$ is the ideal generated by all matrix elements of $U(P \tens \I)U^* - P \tens \I$ and $\rho'$ is the quotient map $\C(\GG) \to \C(\GG)/J'$ then using the same reasoning as the one yielding \eqref{eq:piui0} we find that
\[
(\id \tens \rho')U =
\begin{bmatrix}
\rho'(u_{0,0}) & 0      & \dotsm \\
0              & *      & *      \\
\vdots         & *      & *
\end{bmatrix}
\]
and $\rho'(u_{0,0})\rho'(u_{0,0})^* = \I$. But $(\id \tens \rho')U$ is unitary, so also $\rho'(u_{0,0})^*\rho'(u_{0,0}) = \I$ which means that $\rho'$ factorizes through $\rho$. In other words $J \subset J'$.
\end{proof}

\subsection{Resolution of identity}\label{sect:resolution}\hspace*{\fill}

In this section we will show that the analog of the function $g \mapsto \ket{U(g)\psi}\bra{U(g)\psi}$ in the quantum group setting forms a resolution of identity (up to multiplication by a positive scalar).

\begin{theorem}\label{thm:integration}
Let $\GG$ be a compact quantum group with Haar measure $\bh$, $U \in \B(\cH) \tens \C(\GG)$ an irreducible unitary representation of $\GG$ and let $\psi$ be a vector in $\cH$ of norm $1$. Define $\ket{\Psi} = U(\ket{\psi} \tens \I)$. Then there exists a strictly positive constant $c$ such that
\[
(\id \tens \bh)\bigl(\ket{\Psi}\bra{\Psi}\bigr) = c\I.
\]
\end{theorem}

\begin{proof}
Again as in the proof of Theorem \ref{thm:DeltaBar} and Proposition \ref{prop:inHpsi} we let $\{\xi_0,\xi_1,\dotsc,\xi_n\}$ be an orthonormal basis of $\cH$ with $\xi_0 = \psi$ and $\{u_{i,j}\}$ be matrix elements of $U$ with respect to this basis. Furthermore let $\{\uprho_{i,j}\}$ be the matrix elements of the strictly positive operator $\uprho_U \in \B(\cH)$ (see Section \ref{sect:intro-cqg}).

As in the proof of Theorem \ref{prop:inHpsi} we have
\[
\ket{\Psi}\bra{\Psi} =
\begin{bmatrix}
u_{0,0}u_{0,0}^* & u_{0,0}u_{1,0}^* & \dotsm & u_{0,0}u_{n,0}^* \\
u_{1,0}u_{0,0}^* & u_{1,0}u_{1,0}^* & \dotsm & u_{1,0}u_{n,0}^* \\
\vdots           & \vdots           & \ddots           & \vdots                    \\
u_{n,0}u_{0,0}^* & u_{n,0}u_{1,0}^* & \dotsm & u_{n,0}u_{n,0}^*
\end{bmatrix} \in \B(\cH) \tens \C(\GG).
\]
Now by Woronowicz's orthogonality relations $\bh(u_{a,b}u_{c,d}^*) = \tfrac{\delta_{a,c} \uprho_{d,b}}{\operatorname{Tr}(\uprho_U)}$ for all $a,b,c,d \in \{0,\dotsc,n\}$ (see e.g.~\cite[Theorem 5.7]{Woronowicz-1987-2} or \cite[Theorem 1.4.3]{Neshveyev-Tuset-2008}), so
\[
\begin{aligned}
\bh(u_{a,1}u_{c,1}^*) & = \tfrac{\delta_{a,c} \uprho_{0,0}}{\operatorname{Tr}(\uprho_U)},
& a,c & = 0,\dotsc,n
\end{aligned}
\]
and consequently
\[
(\id \tens \bh)\bigl(\ket{\Psi}\bra{\Psi}\bigr) = \tfrac{\uprho_{0,0}}{\operatorname{Tr}(\uprho_U)} \I = \tfrac{\iTs{\psi}{\uprho_U}{\psi}}{\operatorname{Tr}(\uprho_U)} \I.
\]
If the constant $\iTs{\psi}{\uprho_U}{\psi}$ were zero, we would have $\uprho_U^{\scriptscriptstyle 1/2}\psi = 0$ and consequently $\uprho_U\psi = 0$ which is impossible due to strict positivity of $\uprho_U$.
\end{proof}

Theorem \ref{thm:integration} and a straightforward application of the disintegration formula \eqref{eq:disintegration} yields the following corollary:

\begin{corollary}
Let $\GG$ be a compact quantum group, $U \in \B(\cH) \tens \C(\GG)$ an irreducible unitary representation of $\GG$ an $\psi$ a vector in $\cH$ of norm $1$ defining the family of coherent states
\[
\ket{\Psi}\bra{\Psi} \in \B(\cH) \tens \C(\GG/\HH_\psi).
\]
Let $\HH_\psi$ be the stabilizer subgroup of the state defined by $\psi$ and let $\ph$ be the unique $\GG$-invariant state on $\C(\GG/\HH_\psi)$. Then
\begin{equation}\label{eq:resI}
(\id \tens \ph)\bigl(\ket{\Psi}\bra{\Psi}\bigr) = c\I
\end{equation}
for some strictly positive constant $c$.
\end{corollary}

Let us also remark that in the classical case (and also in case when the \emph{quantum dimension} of the representation $U$ equals its classical dimension, see \cite[Section 1.4]{Neshveyev-Tuset-2008}) we have $\uprho_U = \I$, so the constant $c = \tfrac{\uprho_{0,0}}{\operatorname{Tr}(\uprho_U)}$ equals $\tfrac{1}{\dim{U}}$ which is in agreement with the analogous resolution of identity formula for coherent states on classical compact groups.

\subsection{Reproducing kernel}\label{sect:RKcpt}\hspace*{\fill}

In this section we describe the analog of the reproducing kernel associated to a family of coherent states by Perelomov \cite[Section 2]{Perelomov-1972}, i.e.~the function $(g_1,g_2) \mapsto \is{U(g_1)\psi}{U(g_2)\psi}$.

As before let $\GG$ be a compact quantum group, $U \in \B(\cH) \tens \C(\GG)$ an irreducible unitary representation of $\GG$ and consider the family of coherent states
\[
\ket{\Psi} = U\bigl(\ket{\psi} \tens \I\bigr)
\]
where $\psi \in \cH$ is a fixed vector of norm one.

Let $Q = \ket{\Psi}_{12} \bra{\Psi}_{13}$, where
\begin{itemize}
\item $\ket{\Psi}_{12}$ is the map $\ket{\Psi} \tens \id \colon \cH \tens \C(\GG) \tens \C(\GG) \to \C(\GG) \tens \C(\GG)$,
\item $\bra{\Psi}_{13}$ is the mapping $\C(\GG) \tens \C(\GG) \to \cH \tens \C(\GG) \tens \C(\GG)$ taking defined as the composition of $\id \tens \bra{\Psi}$ with the flip of the first two tensor factors.
\end{itemize}
Using the leg numbering notation we can express $Q$ as
\[
Q = \bigl(\bra{\psi} \tens \I \tens \I\bigr)U^*_{12}U_{13}\bigl(\ket{\psi} \tens \I \tens \I\bigr).
\]
Alternatively one can view $\bra{\Psi}$ and $\ket{\Psi}$ as elements of $\B(\cH,\CC) \tens \C(\GG)$ and $\B(\CC,\cH) \tens \C(\GG)$ respectively and treat $Q$ as the application of the natural pairing between $\B(\cH,\CC)$ and $\B(\CC,\cH) \cong \cH$ on the first leg and tensor product on the second leg to these elements. This operation is very much analogous to the mapping $\smallworoperp$ introduced in \cite[Section 2]{Woronowicz-1987-2}. The difference is that we are using the composition
\[
\B(\cH,\CC) \times \B(\CC,\cH) \longrightarrow \B(\CC) \cong \CC
\]
on the first legs of $\bra{\Psi}$ and $\ket{\Psi}$ while $\smallworoperp$ is defined for elements of $\B(\cH) \tens \C(\GG)$ and uses multiplication in $\B(\cH)$ on the first legs.

As $Q \in \C(\GG) \tens \C(\GG)$, we can consider $Q_{12}$ and $Q_{13}$ as elements of $\C(\GG) \tens \C(\GG) \tens \C(\GG)$ (cf.~Section \ref{sect:intro-cqg}).

\begin{proposition}\label{prop:KK}
Let $c$ be the strictly positive constant from Theorem \ref{thm:integration}. Then $K = c^{-1}Q$ satisfies
\begin{equation}\label{eq:KhK}
(\id \tens \bh \tens \id)\bigl(K_{12} K_{23}) = K.
\end{equation}
\end{proposition}

\begin{proof}
Following the familiar procedure we extend the one-element system $\{\psi\}$ to an orthonormal basis $\{\xi_0,\xi_1,\dotsc,\xi_n\}$ (with $\xi_0 = \psi$) and write $\ket{\Psi}$ in this basis as
\[
\ket{\Psi} =
\begin{bmatrix}
u_{0,0}\\
\vdots\\
u_{n,0}
\end{bmatrix}
\]
where $\{u_{i,j}\}$ are matrix elements of $U$. Then
\begin{equation}\label{eq:Quu}
Q = \sum_i u_{i,0}^* \tens u_{i,0}
\end{equation}
and consequently
\[
\begin{aligned}
(\id \tens \bh \tens \id)(Q_{12} Q_{13})
&=(\id \tens \bh \tens \id)
\Biggl(
\biggl(\sum_i u_{i,0}^* \tens u_{i,0} \tens \I \biggr)
\biggl(\sum_j \I \tens u_{j,0}^* \tens u_{j,0} \biggr)
\Biggr)\\
&= \sum_{i,j} \bh(u_{i,0} u_{j,0}^*) u_{i,0}^* \tens u_{j,0}
= \tfrac{\uprho_{0,0}}{\operatorname{Tr}(\uprho_U)}
\sum_i u_{i,0}^* \tens u_{i,0} = c\:\!Q
\end{aligned}
\]
by Woronowicz's orthogonality relations (cf.~the proof of Theorem \ref{thm:integration}). Clearly $K = c^{-1}Q$ satisfies \eqref{eq:KhK}
\end{proof}

The element $K \in \C(\GG) \times \C(\GG)$ plays the role of the reproducing kernel associated to the family of coherent states $\ket{\Psi}$. Proposition \ref{prop:KK} provides a quantum group version of \cite[Formula (15)]{Perelomov-1972}, i.e.
\[
K(x,z) = \int K(x,y) K(y,z) \, \mathrm{d}y.
\]

The fact that the constant appearing in the definition of the reproducing kernel $K$ is precisely the inverse of the one appearing in the formula \eqref{eq:resI} mirrors the phenomena described for classical groups in \cite{Perelomov-1972}.

Again, as at the end of Section \ref{sect:resolution}, we note that in the case of classical groups (more generally whenever the quantum dimension of $U$ is equal to its classical dimension) the constant $c$ equals $\tfrac{1}{\dim{U}}$ as in the case of ordinary compact groups.

\section{A non-compact example}\label{sect:non-compact}

In this section we will construct and discuss a number of properties of a family of coherent states on a non-compact quantum group $\E_q(2)$ introduced by S.L.~Woronowicz in \cite{Woronowicz-1991-1}. The family of coherent states under consideration will be defined by a vector in a Hilbert space carrying an infinite-dimensional irreducible representation of $\E_q(2)$. The technical nature of the theory of non-compact locally compact quantum groups (\cite{Kustermans-Vaes-2000,Masuda-Nakagami-Woronowicz-2003}) will require the use of many tools from the theory of \cst-algebras and that of Hilbert \cst-modules. For the latter we refer to the textbook of Lance \cite{Lance-1995}. We will use slightly different notation compared to most texts dealing with these topics. In particular
\begin{itemize}
\item the symbol $\LL(E)$ will denote the set of adjointable maps on a Hilbert \cst-module $E$,
\item $\K(E)$ and $\K(\cH)$ will denote the set of compact operators on a Hilbert module $E$ and a Hilbert space $\cH$ (the meaning of ``compact'' in the former case will be the one used in the theory of Hilbert \cst-modules),
\item for a \cst-algebra $A$ the symbol $\M(A)$ will denote the \emph{multiplier algebra} of $A$, so in particular $\M(A) = \LL(A)$ with $A$ viewed as a Hilbert \cst-module over itself in the standard way.
\end{itemize}

\subsection{The quantum \texorpdfstring{$\E(2)$}{E(2)} group}\label{sect:Eq2}\hspace*{\fill}

The quantum version $\E_q(2)$ of the double cover of the classical group of Euclidean motions of $\RR^2$ was defined and first studied in \cite{Woronowicz-1991-1} and the subsequent developments followed e.g.~in \cite{Woronowicz-1992,Baaj-1992,Pal-1996,Woronowicz-Van_Daele-1996}. As our main reference we will, however, use the amazingly well organized and complete thesis of A.~Jacobs \cite{Jacobs-2005}. We should caution the reader, however, that Jacobs has scalar products linear in the left variable which is the opposite of the convention we are employing throughout the paper. This means that some formulas from \cite{Jacobs-2005} must be read with care.

With the exception of the appendix, in the description of the quantum group $\E_q(2)$ we will use the notation of \cite{Jacobs-2005}. The construction of this quantum group (and simultaneously its Pontriagin dual) begins with fixing a ``deformation parameter'' $q\in \left]0,1\right[$ and defining four operators on the Hilbert space $\cH = \ell^2(\ZZ) \tens \ell^2(\ZZ)$:
\[
\begin{aligned}
\ba &= \bm^{\scriptscriptstyle{-1/2}} \tens \bm, & \bb &= \bm^{\scriptscriptstyle{1/2}} \tens \bs,\\
\bc &= \bs \tens \bs, & \bd &= \bs \tens \bm^{-1},
\end{aligned}
\]
where $\bs$ is the shift on $\ell^2(\ZZ)$ ($\bs e_i = e_{i+1}$) and $\bm$ is an unbounded positive self-adjoint operator with core $\operatorname{span}\{e_i \:\vline\: i \in \ZZ\}$ and such that $\bm e_i = q^i e_i$ for all $i \in \ZZ$. For future reference we note that the spectrum of $\bd$ is the set
\[
\overline{\CC^q} = \bigl\{z \in \CC \:\vline\; |z| \in q^\ZZ\bigr\} \cup \{0\}.
\]

The next step is to define the unitary operator $W \in \B(\cH \tens \cH)$ using two special functions $F_q$ and $\chi$. The function $F_q$ is
\[
F_q(z) = \prod_{k=0}^\infty \tfrac{1 + q^{2k}\overline{z}}{1+ q^{2k} z}, \qquad z \in \CC
\setminus \{-1, -q^{-2},-q^{-4},\dotsc\}
\]
(and extended by continuity to all of $\CC$) and $\chi\colon \{q^{\scriptscriptstyle{k/2}} \:\vline\: k \in \ZZ\} \times \TT \to \TT$ is defined by the formula
\[
\chi(q^{\scriptscriptstyle{k/2}},z) = z^k.
\]
We set
\[
W = F_q(\ba\bb \tens \bc\bd)\chi(\ba \tens \I,\I \tens \bc).
\]
Then $W$ is a \emph{modular multiplicative unitary operator} (\cite{Soltan-Woronowicz-2001,Jacobs-2005}) and hence defines a quantum group-like object (it does not have the Haar measure at this point of the construction). The \cst-algebra $\C_0(\E_q(2))$ is by definition the norm closure in $\B(\cH)$ of
\[
\bigl\{(\omega \tens \id)W \:\vline\: \omega \in \B(\cH)_*\bigr\}
\]
and the comultiplication on $\C_0(\E_q(2))$ is defined by the formula
\[
\Delta(x) = W(x \tens I)W^*.
\]
The operator $\bc$ belongs to the multiplier algebra $\M(\C_0(\E_q(2)))$ of $\C_0(\E_q(2))$, $\bd$ is affiliated with it (\cite{Woronowicz-1991-2,Lance-1995}) and $\C_0(\E_q(2))$ is generated by $\bc$ and $\bd$ in the sense of \cite[Definition 3.1]{Woronowicz-1995}.

The closure of the set of right slices:
\[
\bigl\{(\id \tens \omega)W \:\vline\: \omega \in \B(\cH)_*\bigr\}
\]
is a \cst-algebra which is denoted $\C_0(\hh{\E_q(2)})$ and we have
\[
W \in \M\bigl(\C_0(\hh{\E_q(2)}) \tens \C_0(\E_q(2))\bigr).
\]
For us the most important property of $\C_0(\hh{\E_q(2)})$ is that it is responsible for representations of the quantum group $\E_q(2)$. More precisely there is a bijection between representations of the quantum group $\E_q(2)$ and representations of the \cst-algebra $\C_0(\hh{\E_q(2)})$. Under this bijection a representation $\hh{\pi} \in \Mor(\C_0(\hh{\E_q(2)}),\K(\cK))$ corresponds to the unitary representation
\[
U = (\hh{\pi} \tens \id)W \in \M\bigl(\K(\cH) \tens \C_0(\E_q(2))\bigr)
\]
of $\E_q(2)$. Moreover this correspondence preserves irreducibility.

Since the \cst-algebra $\C_0(\hh{\E_q(2)})$ is generated (again in the sense of \cite{Woronowicz-1995}) by the affiliated elements $\ba$, $\ba^{-1}$ and $\bb$, a representation of $\C_0(\hh{\E_q(2)})$ is defined by its values on $\ba$ and $\bb$. The irreducible representations of $\C_0(\hh{\E_q(2)})$ have been classified (see e.g.~\cite[Section 4.3]{Jacobs-2005}). In the  example of a family of coherent states to be discussed below, the irreducible representation of $\E_q(2)$ corresponds to the irreducible representation $\hh{\pi}_0$ of $\C_0(\hh{\E_q(2)})$ acting on $\ell^2(\ZZ)$ defined uniquely by requiring that $\hh{\pi}_0(\ba) = \bm$ and $\hh{\pi}_0(\bb) = \bs$.

The notion of a quantum subgroup of a locally compact quantum group is not very easy to describe in general (\cite{Daws-Kasprzak-Skalski-Soltan-2012}) and we shall not attempt this discussion here. However we can say that in the case of $\E_q(2)$ we will identify a locally compact quantum group $\GG$ with a closed quantum subgroup of $\E_q(2)$ if there is a surjective $*$-homomorphism $\rho$ from $\C_0(\E_q(2))$ onto $\C_0(\GG)$ such that $(\rho \tens \rho) \comp \Delta = \Delta \comp \rho$. An example of this phenomenon (relevant to the coherent states discussed below) is $\rho \colon \C_0(\E_q(2)) \to \C(\TT)$ defined uniquely by $\rho(\bd) = 0$ and $\rho(\bc) = \bz$, where $\bz $ is the canonical generator of $\C(\TT)$, i.e.~the identity function $\bz(\mu) = \mu$ for all $\mu \in \TT$ (see also \cite[Section 4]{Soltan-2010}). Finally let us note that the definition of a quantum subgroup we are adopting is more general than either of the definitions discussed in \cite[Definitions 3.1 and 3.2]{Daws-Kasprzak-Skalski-Soltan-2012} (cf.~\cite[Theorems 3.6 and 3.6]{Daws-Kasprzak-Skalski-Soltan-2012}).

Let us finally discuss the Haar measure $\bh$ of $\E_q(2)$. It was first discovered by S.~Baaj (\cite{Baaj-1992}) and later again by A.~Pal (\cite{Pal-1996}). %We will use the formula for $\bh$ in the form given by Jacobs in \cite[Definition 2.7.8]{Jacobs-2005}.
It is known that $\E_q(2)$ is \emph{unimodular}, i.e.~the weight $\bh$ is both left and right invariant.

The GNS representation for the Haar measure $\bh$ is faithful and we can consider the \cst-algebra as a dense subalgebra of the strong closure $L^\infty(\E_q(2))$ of the image of the GNS representation. We will use standard notation $\gN_{\bh}$ and $\gM_{\bh}$ for the square integrable and integrable elements for $\bh$ (both in the \cst-algebraic and in the von Neumann algebraic context) and we will write $L^2(\bh)$ for the GNS Hilbert space and $\Lambda_{\bh}$ for the GNS map $\gN_{\bh} \to L^2(\bh)$.

Throughout the remainder of the paper we will write $\bA$ for the \cst-algebra $\C_0(\E_q(2))$.

\subsection{The example}\hspace*{\fill}

Let us consider the irreducible representation of $\E_q(2)$ associated with the irreducible representation $\hh{\pi}_0$ of $\C_0(\hh{\E(2)})$, i.e.~$U = (\hh{\pi}_0 \tens \id)W$. One way to realize this in familiar terms is to define $\cK$ to be the subspace $e_0 \tens \ell^2(\ZZ)$ of $\cH$ and note that $\cK$ is an invariant subspace for the operator $W$ and $\bigl.W\bigr|_{\cK \tens \cH}$ is upon the natural identification of $\cK = e_0 \tens \ell^2(\ZZ)$ with $\ell^2(\ZZ)$ simply $F_q(m s \tens \bc \bd)\chi(m \tens \I,\I \tens \bc) = (\hh{\pi}_0 \tens \id)W$.

Now let $\psi = e_0 \tens e_0 \in \cK$ and put $\ket{\Psi} = U(\ket{\psi} \tens \I)$ with the formula understood as follows:
\begin{itemize}
\item the vector $\psi$ defines a bounded linear map $\ket{\psi} \colon \CC \to \cK$,
\item the tensor product $\ket{\psi} \tens \I$ is an adjointable map $\bA \cong \CC \tens \bA \to \cK \tens \bA$ into the exterior tensor product (\cite[Chapter 4]{Lance-1995}),
\item $U \in \M(\K(\cK) \tens \bA) \cong \LL(\cK \tens \bA)$ is an adjointable map $\cK \tens \bA \to \cK \tens \bA$,
\item hence $U(\ket{\psi} \tens \I)$ is an adjointable map $\bA \to \cK \tens \bA$ as Hilbert \cst-modules over $\bA$.
\end{itemize}
Next let $\ket{\Psi}\bra{\Psi}$, where $\bra{\Psi}$ is the adjoint of $\ket{\Psi}$, i.e.~an adjointable map $\cK \tens \bA \to \bA$. It follows that $\ket{\Psi}\bra{\Psi} \in \LL(\cK \tens \bA) \cong \M(\K(\cK) \tens \bA)$.

For $i \in \ZZ$ let $\xi_i$ denote the vector $e_0 \tens e_i \in \cK$ (so $\xi_0 = \psi$) and let
\[
x_i = (\omega_{\xi_i,\xi_0}\tens \id)U.
\]
Note that $\{\xi_i\}_{i \in \ZZ}$ is an orthonormal basis of $\cK$. We will now prove a useful fact that the family $\{x_i\}_{i \in \ZZ}$ forms an orthonormal system with respect to the Haar measure.

\begin{proposition}\label{prop:hxixjstar}
For each $i$ the element $x_i^*$ is square integrable and we have
\[
\bh(x_ix_j^*) = \delta_{i,j}, \qquad i,j \in \ZZ
\]
\end{proposition}

\begin{proof}
First we note that due to the way $U$ was defined, we have
\[
x_i = \iTs{e_0 \tens e_i}{W}{e_0 \tens e_0} = \bigl(\omega_{e_0 \tens e_i,e_0 \tens e_0} \tens \id\bigr)W.
\]
Then \cite[Proposition 2.7.13]{Jacobs-2005} says that $x_i \in \gN_{\bh} \cap \gN_{\bh}^*$ and $\bh(x_i x_i^*) = 1$ (here the reverse linearity/antilinearity of scalar products mentioned in Section \ref{sect:Eq2} is important). In the situation of distinct $i,j \in \ZZ$ we use the formula
\[
\bh(a) = \sum_{k \in \ZZ} q^{-2k} \iTs{e_0 \tens e_k}{a}{e_0 \tens e_k}
\]
valid for all positive $a \in \bA$ (\cite[Definition 2.7.8]{Jacobs-2005}, cf.~\cite{Baaj-1992,Pal-1996}). By the polarization formula we have
\[
\bh(a^*b) = \sum_{k \in \ZZ} q^{-2k} \iTs{e_0 \tens e_k}{a^*b}{e_0 \tens e_k}
\]
for all $a,b \in \gN_{\bh}$ and it remains to use this with $a=x_i^*$ and $b=x_j^*$.

It follows from \cite[Corollary 2.3.14]{Jacobs-2005} that for $i \neq j$ and any $k$ the vectors $x_i^*(e_0 \tens e_k)$ and $x_j^*(e_0 \tens e_k)$ are orthogonal, so $\bh(x_i x_j^*) = 0$.
\end{proof}

The next proposition gives an analog of the expression of $\ket{\Psi}\bra{\Psi}$ in the form \eqref{eq:Psiasmatrix} in the compact case. In order to obtain this expression we let $\{\Xi_{i,j}\}_{i,j \in \ZZ}$ be the matrix units in $\K(\cK)$ corresponding to the orthonormal basis $\{\xi_i\}_{i \in \ZZ}$.

\begin{proposition}
We have $\ket{\Psi}\bra{\Psi} = \sum\limits_{i,j \in \ZZ} \Xi_{i,j} \tens x_ix_j^*$ strictly in the sense that
\[
\sum_{i,j \in F} \Xi_{i,j} \tens x_i x_j^* \xrightarrow[F \subset \ZZ]{} \ket{\Psi}\bra{\Psi}
\]
in strict topology over finite subsets $F \subset \ZZ$.
\end{proposition}

\begin{proof}
For a finite $F \subset \ZZ$ we let $Q_F = \sum\limits_{i \in F}\Xi_{i,i} \tens \I \in \M(\K(\cK) \tens \bA)$. Then $Q_F \xrightarrow[F \subset \ZZ]{} \I$ strictly in $\M(\K(\cK))$ over the set of finite subsets of $\ZZ$ directed by inclusion. Since multiplication is jointly strictly continuous, we obtain $Q_F \ket{\Psi}\bra{\Psi} Q_F \xrightarrow[F \subset \ZZ]{} \ket{\Psi}\bra{\Psi}$ strictly in $\M(\K(\cK)\tens\bA)$.

Finally we have\phantom{\qedhere}
\begin{align}
Q_F \ket{\Psi}\bra{\Psi} Q_F
&= \biggl(\sum\limits_{i \in F}\Xi_{i,i} \tens \I\biggr)
U\bigl(\ket{\psi}\bra{\psi} \tens \I)U^*
\biggl(\sum\limits_{j \in F}\Xi_{j,j} \tens \I\biggr)\nonumber\\
&= \sum_{i,j \in F}
\bigl(\ket{\xi_i}\bra{\xi_i} \tens \I\bigr)U\bigl(\ket{\psi}\bra{\psi} \tens \I\bigr)
U^*\bigl(\ket{\xi_j}\bra{\xi_j}\tens \I\bigr)\nonumber\\
&= \sum_{i,j \in F} \ket{\xi_i}\bra{\xi_j} \tens x_i x_j^*.\tag*{$\qed$}
\end{align}
\end{proof}

In a similar way we can obtain an expression of $\ket{\Psi}$ itself as a strictly convergent series of adjointable maps $\bA \to \cK \tens \bA$: for $a \in \bA$
\begin{equation}\label{eq:ketPsi}
\begin{split}
\ket{\Psi}(a) = U(\psi \tens \I)(a) = U(\psi \tens a)
&= \biggl(\sum_i \ket{\xi_i}\bra{\xi_i} \tens \I\biggr)U(\psi \tens a)\\
&= \sum_i \xi_i \tens \bigl((\omega_{\xi_i,\psi} \tens \id)U\bigr)a = \sum_i \xi_i \tens x_i a.
\end{split}
\end{equation}
This is fully analogous to the expression of $\ket{\Psi}$ as a column vector with entries in $\C(\GG)$ used repeatedly in Section \ref{sect:CSonCQGs}. Furthermore one immediately obtains an expression of $\bra{\Psi}$ as well:
\begin{equation}\label{eq:braPsi}
\bra{\Psi}(\eta \tens b) = \sum_j \is{\xi_j}{\eta}x_j^*b
\end{equation}
for all $\eta \in \cK$ and $b \in \bA$.

\subsection{Resolution of identity}\hspace*{\fill}

\begin{theorem}
We have
\begin{equation}\label{eq:slice-h}
(\id \tens \bh)(\ket{\Psi}\bra{\Psi}) = \I
\end{equation}
in the sense that for any $\xi,\eta \in \cK$ the element $(\omega_{\xi,\eta} \tens \id)(\ket{\Psi}\bra{\Psi})$ belongs to $\gM_{\bh}$ and
\begin{equation}\label{eq:slice-eta-eta}
\bh\Bigl((\omega_{\xi,\eta} \tens \id)\bigl(\ket{\Psi}\bra{\Psi}\bigr)\Bigr) = \is{\xi}{\eta}.
\end{equation}
\end{theorem}

\begin{proof}
First take a vector $\eta \in \cK$ with a \emph{finite} expansion $\eta = \sum \eta^i \xi_i$ in the basis $\{\xi_i\}_{i \in \ZZ}$.
Then
\[
(\omega_{\eta,\eta} \tens \id)\bigl(\ket{\Psi}\bra{\Psi}\bigr)
=\sum_{i,j}
\overline{\eta^i}\eta^j
\bigl((\omega_{\xi_i,\psi} \tens \id)U\bigr)
\bigl((\omega_{\psi,\xi_j} \tens \id)U^*\bigr)
= \sum_{i,j} \overline{\eta^i}\eta^j x_ix_j^*
\]
and hence
\[
\bh\Bigl((\omega_{\eta,\eta} \tens \id)\bigl(\ket{\Psi}\bra{\Psi}\bigr)\Bigr)
= \sum_{i,j}\overline{\eta^i}\eta^j \bh(x_ix_j^*) = \sum_i |\eta^i|^2 = \|\eta\|^2
\]
due to Proposition \ref{prop:hxixjstar}. Note that this is also $\bh(y_\eta^*y_\eta)$, where
\[
y_\eta = \sum_i \eta^i x_i^*.
\]

Now consider an arbitrary vector $\eta \in \cK$ and for a finite $F \subset \ZZ$ let $p_F$ be the projection onto the span of $\{\xi_i\,|\, i \in F\}$. Obviously $\eta_F = p_F\eta \xrightarrow[F \subset \ZZ]{} \eta$ over finite subsets of $\ZZ$ in norm. Note also that
\[
y_{\eta_F} = \sum_{i \in F} \eta^i x_i^*
= \sum_{i \in F} \eta^i
\bigl((\omega_{\xi_0,\xi_i} \tens \id)U^*\bigr)
= (\omega_{\xi_0,\eta_F} \tens \id)U^*
= (\omega_{\psi,\eta_F} \tens \id)U^*
= \bra{\Psi}\bigl(\ket{\eta_F} \tens \I\bigr)
\]
(composition of an adjointable map from $\bA$ to $\cK \tens \bA$ and an adjointable map on $\cK \tens \bA$), so since $\bra{\Psi}$ is a contraction, we obtain $y_F \xrightarrow[F \subset \ZZ]{} \bra{\Psi}(\ket{\eta} \tens \I)$ which we will denote by $\eta_F$ as before. Finally observe that
\[
y_\eta^*y_\eta = (\omega_{\eta,\eta} \tens \id)\bigl(\ket{\Psi}\bra{\Psi}\bigr)
\]
which is best seen if we use the mapping $\ket{\eta}$ instead of $\eta$ and hence have
\[
y_\eta^*y_\eta = \bigl(\bra{\eta} \tens \I\bigr) \ket{\Psi}\bra{\Psi} \bigl(\ket{\eta} \tens \I \bigr).
\]
Now for any finite $F,G \subset \ZZ$ we have
\[
\bigl\|\Lambda_{\bh}(y_{\eta_F}) - \Lambda_{\bh}(y_{\eta_G})\bigr\|^2
= \bh\bigl((y_{\eta_F} - y_{\eta_G})^*(y_{\eta_F} - y_{\eta_G})\bigr)
= \bh\bigl(y_{\eta_{F \div G}}^*y_{\eta_{F \div G}}\bigr)
= \|\eta_{F \div G}\|^2 = \|\eta_F - \eta_G\|^2,
\]
so the net $(\Lambda_{\bh}(y_{\eta_F}))_{F \subset \ZZ}$ is Cauchy. As the GNS map $\Lambda_{\bh}$ is closed, we find that $y_\eta \in \gN_{\bh}$ and
\[
\bh(y_\eta^* y_\eta) = \|\eta\|^2
\]
for all $\eta \in \cK$. This establishes \eqref{eq:slice-eta-eta} for $\xi = \eta$. The general case follows by polarization.
\end{proof}

\subsection{Stabilizer subgroup}\hspace*{\fill}

We now pass to the definition and study of the quantum stabilizer subgroup of $\psi$ and the corresponding homogeneous space. Our approach will be analogous to the description of the quantum stabilizer for compact quantum groups given in Proposition \ref{prop:Hpsi2}.

As explained in Section \ref{sect:Eq2}, closed quantum subgroups of $\E_q(2)$ are locally compact quantum groups $\GG$ together with surjective $*$-homomorphisms $\rho \colon \bA \to \C_0(\GG)$ intertwining the respective comultiplications. In this picture $\rho$ is analogous to the operation of restricting functions on the group to the subgroup. In particular, given a representation $V$ of $\E_q(2)$ on a Hilbert space $\cL$, i.e.~a unitary $V \in \M(\K(\cK) \tens \bA)$ such that $(\id \tens \Delta)V = V_{12} V_{13}$, we can consider the \emph{restriction} of $V$ to the subgroup $\GG$, which by definition is $(\id \tens \rho)V$. We will use this notion in our definition of the quantum stabilizer subgroup of the state $\psi$. Furthermore we will say that a quantum subgroup $\GG_1$ defined by $\rho_1 \colon \bA \to \C_0(\GG_1)$ is \emph{larger} than $\GG_2$ defined by $\rho_2 \colon \bA \to \C_0(\GG_2)$ if there is $\sigma \in \Mor(\C_0(\GG_1),\C_0(\GG_2))$ such that $\rho_2 = \sigma \comp  \rho_1$.

\begin{definition}\label{def:stabEq2}
Let $\widetilde{\HH}$ be a quantum subgroup of $\E_q(2)$ with the corresponding morphism
\[
\widetilde{\rho} \in \Mor\bigl(\bA,\C_0(\widetilde{\HH})\bigr).
\]
We say that $\widetilde{\HH}$ \emph{preserves the state $\psi$} if the restriction $V = (\id \tens \widetilde{\rho})$ of $U$ to $\widetilde{\HH}$ satisfies
\begin{equation}\label{eq:invariant}
V\bigl(\ket{\psi}\bra{\psi} \tens \I\bigr)V^* = \bigl(\ket{\psi}\bra{\psi} \tens \I\bigr).
\end{equation}

The \emph{stabilizer subgroup} of the state $\psi$ is the largest quantum subgroup $\HH_\psi \subset \E_q(2)$ which preserves $\psi$, i.e.~ a subgroup defined by $\rho_\psi \in \Mor(\bA,\C_0(\HH_\psi))$ such that for any subgroup $\widetilde{\HH}$ which preserves $\psi$ as above, the morphism $\widetilde{\rho}$ factorizes through $\rho_\psi$.
\end{definition}

\begin{remark}
Definition \ref{def:stabEq2} can be introduced for more general quantum groups than only $\E_q(2)$ and for arbitrary representations and distinguished vectors inviting the question whether it exists in these more general situations.
\end{remark}

\begin{remark}
Since $V$ in equation \eqref{eq:invariant} is unitary, this equation is equivalent to
\begin{equation}\label{eq:invariantstar}
V^*\bigl(\ket{\psi}\bra{\psi} \tens \I\bigr)V = \bigl(\ket{\psi}\bra{\psi} \tens \I\bigr).
\end{equation}
\end{remark}

\begin{theorem}
The stabilizer subgroup of $\psi$ is $\TT$ given by the morphism $\rho$ described in Section \ref{sect:Eq2}.
\end{theorem}

\begin{proof}
Let $\widetilde{\HH}$ be quantum subgroup of $\E_q(2)$ with corresponding morphism $\widetilde{\rho}\in\Mor(\bA,\C_0(\widetilde{\HH}))$ and let $V = (\id \tens \widetilde{\rho})U$. We decompose $V$ according to the splitting $\cK = \CC\psi \oplus \{\psi\}^\perp$ into a the matrix
\[
\begin{bmatrix}
\alpha & \beta \\
\gamma & \delta
\end{bmatrix}
\]
with
\[
\begin{aligned}
\alpha &\in \M\bigl(\bA\bigr), & \beta & \in \LL\bigl(\{\psi\}^\perp \tens \bA,\bA\bigr),\\
\gamma &\in \LL\bigl(\bA,\{\psi\}^\perp \tens \bA\bigr), & \delta & \in \M\bigl(\{\psi\}^\perp \tens \bA\bigr).
\end{aligned}
\]
Then equation \eqref{eq:invariant} means
\[
\begin{bmatrix}
\alpha \alpha^* & \alpha \gamma^* \\
\gamma \alpha^* & \gamma \gamma^*
\end{bmatrix}
=
\begin{bmatrix}
\I & 0 \\
0  & 0
\end{bmatrix}
\]
while \eqref{eq:invariantstar} is
\[
\begin{bmatrix}
\alpha^* \alpha & \alpha^* \beta \\
\beta^* \alpha  & \beta^* \beta
\end{bmatrix}
=
\begin{bmatrix}
\I & 0 \\
0  & 0
\end{bmatrix}.
\]
In particular $\alpha$ must be unitary. On the other hand $\alpha$ being unitary implies $\beta = 0$ and $\gamma = 0$ because $V$ itself is unitary.

Now if we apply the same matrix decomposition to the representation $U$ then the upper left corner will be $ \iTs{\psi}{U}{\psi} = x_0$ and hence $\alpha = \widetilde{\rho}(x_0)$. In other words the restriction of $U$ to the subgroup $\HH$ preserves the state $\psi$ if and only if $\widetilde{\rho}(x_0)$ is unitary.

Now let us examine the operator $x_0$. From \cite[Corollary 2.3.14]{Jacobs-2005} we know that $x_0$ is diagonal in the basis $\{\xi_i\}_{i \in \ZZ}$ and
\[
x_0 \xi_k = B(0,1-k) \xi_k,
\]
where
\[
B(r,s) = \tfrac{1}{2\pi} \int\limits_0^{2\pi} F_q\bigl(q^s\ee^{\ii \theta}\bigr)\,\ee^{-\ii r \theta}
\,\mathrm{d}\theta
\]
are the Fourier coefficients of the restriction of $F_q$ to circles of radii $q^s$. Note that the operator $|\bd|$ restricted to $\cK$ is also diagonal in the basis $\{\xi_i\}_{i \in \ZZ}$ ($|\bd|\xi_i = q^{-i}\xi_i$) and we have $x_0 = f(|\bd|)$, where $f$ is a function such that $f(q^k) = B(0,1+k)$ ($k \in \ZZ$). For example we can take
\[
f(t) = \tfrac{1}{2\pi} \int\limits_0^{2\pi} F_q\bigl(qt\ee^{\ii \theta}\bigr)
\,\mathrm{d}\theta, \qquad t \in \left[0,+\infty\right[.
\]
Now the coefficients $B(0,s)$ are strictly smaller than $1$ because they are averages of the continuous function $\TT \ni z \mapsto F_q(q^sz) \in \TT$ which is not constant. It follows that $|f(t)|<1$ for $t>0$ and consequently the element $\widetilde{\rho}(x_0) = f(\widetilde{\rho}(|\bd|))$ is unitary if and only if $\widetilde{\rho}(|\bd|) = 0$.

The conclusions are:
\begin{itemize}
\item the subgroup $\TT$ described by the morphism $\rho$ such that $\rho(\bd) = 0$ and $\rho(\bc) = \bz$ (the canonical generator of $\C(\TT)$, cf.~Section \ref{sect:Eq2}) preserves the state $\psi$,
\item if $\widetilde{\HH}$ is a subgroup of $\E_q(2)$ defined by $\widetilde{\rho} \in \Mor(\bA,\C_0(\widetilde{\HH}))$ which preserves the state $\psi$ then $\widetilde{\rho}(\bd) = 0$ and consequently $\widetilde{\rho}$ factors through $\rho$.\qedhere
\end{itemize}
\end{proof}

From now let us denote the subgroup $\TT \subset \E_q(2)$ by $\HH_\psi$. The action of $\HH_\psi$ on $\bA$ is given by the morphism
\[
\tau = (\id \tens \rho)\comp\Delta \in \Mor(\bA,\bA \tens \C(\HH_\psi))
\]
and the quantum homogeneous space $\E_q(2)/\HH_\psi$ is defined as in the compact case:
\[
\C_0\bigl(\E_q(2)/\HH_\psi\bigr)
= \bigl\{ x \in \bA \:\vline\: \tau(x) = x \tens \I \bigr\}.
\]

\begin{proposition}\label{prop:invPsi}
We have $\ket{\Psi}\bra{\Psi} \in \M(\K(\cK) \tens \C_0(\E_q(2)/\HH_\psi))$.
\end{proposition}

\begin{proof}
We have
\[
\M\bigl(\K(\cK) \tens \C_0(\E_q(2)/\HH_\psi)\bigr)
= \bigl\{ X \in \M\bigl(\K(\cK) \tens \bA\bigr) \:\vline\:
(\id \tens \tau)(X) = X \tens \I \bigr\}
\]
(here $\tau$ is the extension of $\tau \colon \bA \to \M(\bA \tens \C(\HH_\psi))$ to the multiplier algebra, cf.~\cite[Proof of Theorem 5.1]{Soltan-2010}). Furthermore denoting by $V$ the restriction of $U$ to $\HH_\psi$: $V = (\id \tens \rho)U$ we have
\[
\begin{aligned}
(\id \tens \tau)\bigl(\ket{\Psi}\bra{\Psi}\bigr)
&= (\id \tens \id \tens \rho)(\id \tens \Delta)\bigl(\ket{\Psi}\bra{\Psi}\bigr)\\
&= (\id \tens \id \tens \rho)(\id \tens \Delta)\bigl(U(\ket{\psi}\bra{\psi} \tens \I)U^*\bigr)\\
&= (\id \tens \id \tens \rho)\bigl(
U_{12}U_{13}(\ket{\psi}\bra{\psi} \tens \I \tens \I)U^*_{13}U^*_{12}
\bigr)\\
&= U_{12}V_{13}(\ket{\psi}\bra{\psi} \tens \I \tens \I)V^*_{13}U^*_{12}\\
&= U_{12}\bigl(V(\ket{\psi}\bra{\psi} \tens \I)V^*\bigr)_{13}U^*_{12}\\
&= U_{12}(\ket{\psi}\bra{\psi} \tens \I \tens \I)U^*_{12}\\
&=\bigl(U(\ket{\psi}\bra{\psi} \tens \I)U^*\bigr) \tens \I
= \ket{\Psi}\bra{\Psi} \tens \I.
\end{aligned}
\]
due to \eqref{eq:invariant}.
\end{proof}

We now turn to the the analog of formula \eqref{eq:resI} in the current non-compact example. First, since $\E_q(2)$ and $\HH_\psi = \TT$ are unimodular (\cite[Theorem 2.7.9]{Jacobs-2005}), the condition guaranteeing the existence of an invariant weight on $\E_q(2)/\HH_\psi$ described in \cite[Theorem 4.4]{Brannan-Chirvasitu-Viselter-2020} is satisfied and there is a (unique up to scaling) n.s.f.~weight $\ph$ on $L^\infty(\E_q(2)/\HH_\psi)$ which is invariant under the action of $\HH_\psi$, i.e.
\[
\ph\bigl((\omega \tens \id)\tau(x)\bigr) = \ph(x)\omega(\I)
\]
for all $x$ integrable for $\ph$ and any normal positive functional on $L^\infty(\E_q(2))$ (see \cite{Krajczok-2026} for a more in-depth discussion of invariance).

These results discuss the weight $\ph$ as defined on the von Neumann algebra $L^\infty(\E_q(2)/\HH_\psi)$, which contains $\C_0(\E_q(2)/\HH_\psi)$ and $\M(\C_0(\E_q(2)/\HH_\psi))$, but the fact that it is densely defined on either of these \cst-algebras requires a separate argument. For example it follows from \cite[Lemma 4.7]{Brannan-Chirvasitu-Viselter-2020} which says that $\bh = \ph \comp E$, where $E$ is the canonical conditional expectation $\bA \to \C_0(\E_q(2)/\HH_\psi)$ (see \cite[Section 5]{Soltan-2010}) and since $E$ is the identity on elements of $\M(\C_0(\E_q(2)/\HH_\psi))$, our formula \eqref{eq:slice-h} and Proposition \ref{prop:invPsi} prove that
\[
(\id \tens \ph)\bigl(\ket{\Psi}\bra{\Psi}\bigr) = \I.
\]

The quantum homogeneous space $\E_q(2)/\HH_\psi = \E_q(2)/\TT$ does not quite fit into the general framework for quantum homogeneous spaces proposed in \cite{Vaes-2005} because the quantum group $\E_q(2)$ is not regular (see \cite{Baaj-1992}), but since $\TT$ is compact, all the possible difficulties are easily circumvented as e.g.~in \cite{Soltan-2010}. We caution the reader that the description of $\C_0(\E_q(2)/\TT)$ in that reference is incorrect. In the appendix we correct this result and show that $\C_0(\E_q(2)/\TT)$ is isomorphic to a proper subalgebra of the algebra described in \cite[Section 4]{Soltan-2010}.

\subsection{Reproducing kernel}\hspace*{\fill}

Define
\begin{equation}\label{eq:Psi12Psi13}
K = \bigl(\bra{\psi} \tens \I \tens \I\bigr)
U^*_{12}U_{13}
\bigl(\ket{\psi} \tens \I \tens \I \bigr) = \bra{\Psi}_{12}\ket{\Psi}_{13}
\end{equation}
where
\begin{itemize}
\item $\ket{\Psi}_{13}$ denotes the adjointable mapping $\bA \tens \bA \to \cK \tens \bA \tens \bA$ taking $a \tens b$ to $(\mathrm{flip} \tens \id)(a \tens \ket{\Psi}(b))$,
\item $\bra{\Psi}_{12}$ denotes $\bra{\Psi} \tens \id \colon \cK \tens \bA \tens \bA \to \bA \tens \bA$
\end{itemize}
(cf.~Section \ref{sect:RKcpt}).

It follows that $K \in \LL(\bA \tens \bA) \cong \M(\bA \tens \bA)$ and it is the analog of the reproducing kernel associated with a family of coherent states as in \cite[Section 2]{Perelomov-1972}. As in the case of compact quantum groups we have the analog of \cite[Formula (15)]{Perelomov-1972}:
\begin{equation}\label{eq:KKK}
(\id \tens \bh \tens \id)(K_{12}K_{23}) = K.
\end{equation}
On the formal level this is quite obvious: taking into account formulas \eqref{eq:ketPsi} and \eqref{eq:braPsi} we find that the adjointable map $K \colon \bA \tens \bA \to \bA \tens \bA$ maps any simple tensor $a \tens b$ to
\[
\sum_{i,j} \is{\xi_j}{\xi_i} x_j^* a \tens x_j b = \sum_i x_i^* a \tens x_i b,
\]
so that
\begin{equation}\label{eq:Kseries}
K = \sum_i x_i^* \tens x_i
\end{equation}
with the series strictly convergent in $\LL(\bA \tens \bA) \cong \M(\bA \tens \bA)$ (cf.~\eqref{eq:Quu}). Consequently
\[
K_{12} K_{23} = \sum_{i,j} x_i^* \tens x_i x_j^* \tens x_j.
\]
and we obtain \eqref{eq:KKK} by a formal application of Proposition \ref{prop:hxixjstar}.

We will propose two more rigorous ways to understand \eqref{eq:KKK}. The first one is within the framework of Hilbert-Schmidt operators on the GNS Hilbert space $L^2(\bh)$ for the Haar measure. As before we let $\Lambda_{\bh}$ be the GNS map $\gN_{\bh} \to L^2(\bh)$ and let $\mathcal{N}_{\bh}$ denote the range of $\Lambda_{\bh}$. Consider finite sums of simple tensors of the form
\[
X = \sum_{n=1}^N u_n \tens v_n
\]
with $u_1,\dotsc,u_N,v_1^*\dotsc,v_N^* \in \gN$. Each such $X$ defines a bounded $T_X$ on $L^2(\bh)$:
\[
T_X = \sum\limits_{n=1}^N \ket{\bigl.\bigr.\Lambda_{\bh}(u_n)}\bra{\bigl.\bigr.\Lambda_{\bh}(v_n^*)}.
\]
Note that the value of $T_X$ on $\Lambda_{\bh}(a) \in \mathcal{N}_{\bh}$ is
\[
\Lambda\Bigl((\id \tens \bh)\bigl(X(\I \tens a)\bigr)\Bigr).
\]
And the composition of $T_X$ with $T_Y$ for
\[
Y = \sum_{m=1}^M u'_m \tens v'_m
\]
is $T_Z$, where
\[
Z = (\id \tens \bh \tens \id)(X_{12} Y_{23}).
\]

Now for a finite $F \subset \ZZ$ let
\[
K_F = \sum_{i \in F} x_i^* \tens x_i.
\]
Then $T_{K_F}$ is the projection onto the subspace spanned by $\{\Lambda_{\bh}(x_i^*) \:\vline\: i \in F\}$. It follows that denoting by $T$ the orthogonal projection onto ${\operatorname{span}\{\Lambda_{\bh}(x_i^*) \:\vline\: i \in \ZZ\}}$ we have $T_{K_F} \xrightarrow [F \subset \ZZ]{} T$ strongly over finite subsets of $\ZZ$. Note that we, of course, have $T^2 = T$.

Furthermore if $F_1$ and $F_2$ are finite subsets of $\ZZ$ then $T_{K_{F_1}} T_{K_{F_2}} = T_{K_{F_1 \cap F_2}}$, so $T = T^2$ is the strong limit over pairs $(F_1,F_2)$ of finite subsets of $\ZZ$ of operators with kernels
\[
(\id \tens \bh \tens \id)\bigl((K_{F_1})_{12} (K_{F_2})_{23}\bigr).
\]
Thus equation \eqref{eq:KKK} means that the integral operator with kernel $K$ is a projection.

We now pass to the second analytic interpretation of \eqref{eq:KKK}: we will show that the left-hand side of this equation makes sense as a ``slice with a weight'' as discussed e.g.~in \cite{Kustermans-Vaes-1999} and that the application of the slice map actually yields the right-hand side of this equation.

\begin{theorem}
The element $K_{12}K_{23} \in \M(\bA \tens \bA \tens \bA)$ belongs to the domain of the slice map $(\id \tens \bh \tens \id)$ and we have $(\id \tens \bh \tens \id)(K_{12}K_{23}) = K$.
\end{theorem}

\begin{proof}
The results of \cite{Kustermans-Vaes-1999} provide a directed set $\mathcal{G}_{\bh}$ of positive functionals on $\bA$ such that $\bh(x) = \lim\limits_{\omega \in \mathcal{G}_{\bh}}\omega(x)$ for all positive $x \in \bA$. For $\omega \in \mathcal{G}_{\bh}$ let $D_\omega = (\id \tens \omega)(\ket{\Psi}\bra{\Psi})$, so that $(D_\omega)_{\omega \in \mathcal{G}_{\bh}}$ is an increasing net in $\M(\K(\cK))=\B(\cK)$. Formula \eqref{eq:slice-eta-eta} says that $\iTs{\eta}{D_\omega}{\eta} \xrightarrow[\omega \in \mathcal{G}_{\bh}]{} \|\eta\|^2$ for any $\eta \in \cK$ in a non-decreasing way, and hence $D_\omega$ increases strongly to $\I$ as $\omega \in \mathcal{G}_{\bh}$ (the fact that in this case convergence of matrix elements implies strong convergence is \cite[Theorem 3.15]{Soltan-2018}).

Next, in analogy to how we defined $K$ by \eqref{eq:Psi12Psi13}, consider $\ket{\Psi}$ as a map $\bA \tens \bA \tens \bA \to \cK \tens \bA \tens \bA \tens \bA$ in three ways:
\[
\begin{aligned}
V_1 & = \ket{\Psi} \tens \id \tens \id,\\
V_2 & = (\mathrm{flip} \tens \id \tens \id) \comp \bigl(\id \tens \ket{\Psi} \tens \id\bigr),\\
V_2 & = (\mathrm{flip} \tens \id \tens \id) \comp \bigl(\id \tens \mathrm{flip} \tens \id\bigr)
\comp (\id \tens \id \tens \ket{\Psi}).
\end{aligned}
\]
With this elaborate notation we have
\[
K_{12} K_{23} = V_1^*V_2V_2^*V_3.
\]
Now for any $Z \in \LL(\bA \tens \bA, \cK \tens \bA \tens \bA)$ let $\widetilde{Z}$ denote the map $Z$ acting  on the first and third leg of $\bA \tens \bA \tens \bA$ with the image placed on the first, third and fourth legs:
\[
\widetilde{Z} = (\id \tens \id  \tens \mathrm{flip}) \comp
(Z \tens \id) \comp (\id \tens \mathrm{flip}).
\]
Then for any $\omega \in \mathcal{G}_{\bh}$
\[
(\id \tens \omega \tens \id)\bigl(\widetilde{Z}^* V_2 V_2^* \widetilde{Z}\bigr) = Z^* (D_\omega \tens \I) Z.
\]
Furthermore for $X \in \bA \tens \bA$ we have
\[
\Bigl\|\bigl(Z^*(D_\omega \tens \I)Z - Z^*Z\bigr)X\Bigr\| \leq
\|Z^*\| \Bigl\|\bigl((D_\omega \tens \I) - \I\bigr)ZX\Bigr\|
\xrightarrow[\omega \in \mathcal{G}_{\bh}]{} 0.
\]
Indeed, this is clear for $X$ a simple tensor, and hence for $X$ in $\bA \atens \bA$. The convergence for any $X \in \bA \tens \bA$ follows from the fact that all operators $D_\omega$ are uniformly bounded. Since $Z^*(D_\omega \tens \I)Z - Z^*Z$ is self-adjoint, we also have
\[
\Bigl\|X\bigl(Z^*(D_\omega \tens \I)Z - Z^*Z\bigr)\Bigr\|
\xrightarrow[\omega \in \mathcal{G}_{\bh}]{} 0.
\]
for any $X \in \bA \tens \bA$, so $(\id \tens \omega \tens \id)(\widetilde{Z}^* V_2 V_2^* \widetilde{Z}) \xrightarrow[\omega \in \mathcal{G}_{\bh}]{} Z^*Z$ strictly in $\M(\bA \tens \bA)$. It follows that $\widetilde{Z}^* V_2 V_2^* \widetilde{Z}$ is integrable for the slice map and $(\id \tens \bh \tens \id)(\widetilde{Z}^* V_2 V_2^* \widetilde{Z}) = Z^*Z$ (\cite[Definition 3.1 and Notation 3.7]{Kustermans-Vaes-1999}).

Now let us take $Z_k = \ket{\Psi}_{12} + \ii^k \ket{\Psi}_{13}$. Then $\widetilde{Z_k} = V_1 +\ii^k V_3$ and
\[
\tfrac{1}{4}\sum_{k=0}^3 \ii^{-k} \widetilde{Z_k}* V_2V_2^* \widetilde{Z_k}
= V_1^*V_2V_2^* V_3.
\]
Consequently
\[
\tfrac{1}{4}\sum_{k=0}^3 \ii^{-k} Z_k^*Z_k = (\id \tens \bh \tens \id)
\biggl(\tfrac{1}{4}\sum_{k=0}^3 \ii^{-k} \widetilde{Z_k}* V_2V_2^* \widetilde{Z_k}\biggr)
= (\id \tens \bh \tens \id) (V_1^*V_2V_2^* V_3)
= (\id \tens \bh \tens \id) (K_{12}K_{23}).
\]
But of course
\[
\tfrac{1}{4}\sum_{k=0}^3 \ii^{-k} Z_k^*Z_k
= \bra{\Psi}_{12} \ket{\Psi}_{13} = K
\]
which shows that $K_{12}K_{23}$ is in the domain of the slice map $\id \tens \bh \tens \id$ and formula \eqref{eq:KKK} holds.
\end{proof}

\section*{Appendix: The quantum homogeneous space \texorpdfstring{$\E_q(2)/\TT$}{Eq(2)/T}}

The quantum homogeneous space $\E_q(2)/\TT$ parametrizing the family of coherent states discussed above was the subject of investigation in \cite[Section 4]{Soltan-2010}. It turns out that there is an error in Proposition 4.1 in that paper. The algebra $\C_0(\E_q(2)/\TT)$ was misidentified as the crossed product $\C_0(\ZZ \cup \{+\infty\}) \rtimes \ZZ$ with action by translation. In fact $\C_0(\E_q(2)/\TT)$ is a proper subalgebra of this crossed product.

We take the opportunity to correct the statement and the proof of \cite[Proposition 4.1]{Soltan-2010}.

The presentation of the algebra $\bB$ in \cite{Soltan-2010} is based on the original version from \cite{Woronowicz-1991-1} and differs slightly from the one used in \cite{Jacobs-2005} and adopted in this paper. Instead of the operators $\bc$ and $\bd$ Woronowicz uses operators $\bv$ and $\bn$ (on the same Hilbert space) which are related to $\bc$ and $\bd$ by a unitary $V\in \B(\cH)$:
\[
\bv = V \bc V^*
\quad\text{and}\quad
\bn = V \bd V^*
\]
and $V (e_i \tens e_j) = e_{-j} \tens e_{i - j}$ for all $i,j \in \ZZ$. In what follows we will use $\bv$ and $\bn$ in our presentation in order to easily relate the results to the language used in \cite{Soltan-2010}.

\begin{proposition}
Let $\bB = \C_0(\E_q(2)/\TT)$, and put $X = \bv \bn$. Then
\begin{enumerate}
\item\label{prop:A1} $\bB$ is the closure of the set of finite sums of the form
\[
\sum_k f_k(\bn)\bv^k,
\]
where for each $k$ the function $f_k \in \C_0(\overline{\CC^q})$ is such that
\begin{equation}\label{eq:condition}
f_k(\mu z)=\mu^k f_k(z), \qquad \mu\in\TT,\: z\in\overline{\CC^q}.
\end{equation}
\item\label{prop:A2} the operator $X$ is affiliated with $\bB$ {\rm (}\cite[Definition 1.1]{Woronowicz-1991-2}{\rm )}.
\item\label{prop:A3} The \cst-algebra $\bB$ is generated by $X$ in the sense of \cite[Definition 3.1]{Woronowicz-1995}.
\item\label{prop:A4} Let $P_+$ be the projection of $\ell^2(\ZZ)$ onto $\operatorname{\overline{span}}\{e_i \:\vline\: i \geq 0\}$. Then
\[
\bB \cong \K\bigl(\ell^2(\ZZ)\bigr) + \CC P_+.
\]
\end{enumerate}
\end{proposition}

\begin{proof}
The proof of statement \eqref{prop:A1} is correct in \cite{Soltan-2010}. We will address statements \eqref{prop:A2}--\eqref{prop:A4}.

It is stated in \cite[Proof of Proposition 4.1]{Soltan-2010} that the $z$-transform of $X$ belongs to $\bB$. This is a misprint as this cannot occur (it would imply that $\bB$ is unital). The correct statement is that $z_X \in \M(\bB)$ which follows from the fact that it is invariant under the action of $\TT$. Furthermore $\I - z_X^*z_X = (\I + \bn^*\bn)^{-1}$ is a strictly positive element of $\bB$ and these two facts imply that $X$ is affiliated with $\bB$. The proof that $\bB$ is generated by $X$ (i.e.~statement \eqref{prop:A3}) based on \cite[Theorem 3.3]{Woronowicz-1995} is correct in \cite{Soltan-2010}, but one detail needs some additional comments: under a representation $\pi$ of $\bB$, the radial part of $\pi(X)$ can have a non-zero kernel. On $\ker\pi(X)$, however, every term of the form
\begin{equation}\label{eq:theform}
\pi\bigl(f_k(\bn)\bv^k\bigr) = \pi\Bigl(f_k\bigl(|X|\bigr)U^k\Bigr)
\end{equation}
(where $X=U|X|$ is the polar decomposition of $X$) of non-zero degree $k$ vanishes because $f_k(0)=0$ for $k \neq 0$, as for $k \neq 0$ we have $f_k(0) = \lim\limits_{n\to\infty}f_k(\mu q^n) = \mu^k \lim\limits_{n\to\infty}f_k(q^n) = \mu^k f_k(0)$ for any $\mu \in \TT$, so $f_k(0) = 0$. Furthermore the degree-zero term acts there by the scalar $f_0(0)$. On the orthogonal complement, the polar part and absolute value of $\pi(X)$ determine each term of the form \eqref{eq:theform}. Thus $\pi(X)$ determines $\pi$ on the dense subset of $\bB$ by statement \eqref{prop:A1}.

As already mentioned statement \eqref{prop:A4} is incorrect in the original formulation. Let us begin by noting that since
\[
U(e_i \tens e_j) = e_{i-1} \tens e_{j+1}\quad\text{and}\quad
|X|(e_i \tens e_j) = q^i e_i \tens e_j
\]
we find that for each $m \in \ZZ$ all operators of the form
\begin{equation}\label{eq:theform2}
f_k(\bn)\bv^k = f_k\bigl(|X|\bigr)U^k
\end{equation}
(with $f_k$ satisfying \eqref{eq:condition}) preserve the subspace
\[
\operatorname{\overline{span}}\bigl\{ e_i \tens e_j \:\vline\: i+j = m \bigr\}
= \operatorname{\overline{span}}\bigl\{ e_i \tens e_{i+m} \:\vline\: i \in \ZZ \bigr\}
\]
which is isomorphic to $\ell^2(\ZZ)$ via $e_i \tens e_{i+1} \mapsto e_i$. Via this isomorphism  \eqref{eq:theform2} becomes $M_{a^k}\bs^{-k}$, where $M_{a^k}$ is the multiplication by the sequence $(a^k(i))_{i \in \ZZ}$ defined by $a^k(i) = f_k(i)$. This is independent of $m$, so the (identity) representation of $\bB$ on $\cH$ is unitarily equivalent to an infinite direct sum of copier of the representation acting as
\begin{equation}\label{eq:therep}
\bB \ni f_k(\bn)\bv^k \longmapsto M_{a^k}\bs^{-k} \in \B\bigl(\ell^2(\ZZ)\bigr).
\end{equation}
Consequently $\bB$ is isomorphic to the range of this representation.

It remains to determine this range and it is achieved by analyzing the possible sequences $a^k$ which can occur. By the properties of functions satisfying \eqref{eq:condition} mentioned above, if $k \neq 0$ then $\lim\limits_{i \to -\infty}a^k(i) = 0$ as well as $\lim\limits_{i \to +\infty}a^k(i) = 0$ and there are no other conditions on $a^k$. In the case $k = 0$, however, we have $\lim\limits_{i \to -\infty}a^0(i) = 0$, but $\lim\limits_{i \to \infty}a^0(i) = f_0(0)$ can be any scalar and this is the complete description of the possible sequences $a^0$.

In the former case ($k \neq 0$) the operator $M_{a^k}$ is compact and in the latter case ($k = 0$) the operator $M_{a^0} - f_0(0)P_+$ is compact. Moreover $P_+$ is the operator representing $f_0(\bn) \bv^0$ for appropriately chosen $f_0$, so it belongs to the image of $\bB$ under \eqref{eq:therep}. It follows therefore that $\bB$ is isomorphic to $\K(\ell^2(\ZZ)) \oplus \CC P_+$.
\end{proof}

\section*{Acknowledgements/AI Disclosure}

The author wishes to thank Jacek Krajczok and Jan Derezi\'nski for informative discussions on topics ranging from invariant weights to coherent states. The author also acknowledges the use of ChatGPT (OpenAI, GPT-4o) during the preparation of this manuscript to review the contents of some of its preliminary versions, which helped identify the error in \cite[Proposition 4.1]{Soltan-2010}.

\end{document}